\documentclass[12pt]{amsart}
\usepackage{amsmath,amssymb,amsthm,mathtools}
\usepackage{mathrsfs}
\usepackage{xcolor} % revised passages are shown in red
\usepackage{enumitem}
\usepackage{microtype}
\usepackage{cite}
\usepackage[colorlinks=true,linkcolor=blue,citecolor=blue,urlcolor=blue]{hyperref}
\usepackage[margin=1.08in]{geometry}
\allowdisplaybreaks
\numberwithin{equation}{section}

\newtheorem{theorem}{Theorem}[section]
\newtheorem{proposition}[theorem]{Proposition}
\newtheorem{lemma}[theorem]{Lemma}
\newtheorem{corollary}[theorem]{Corollary}

\theoremstyle{remark}
\newtheorem{remark}[theorem]{Remark}

\newcommand{\R}{\mathbb R}
\newcommand{\Z}{\mathbb Z}
\newcommand{\N}{\mathbb N}
\newcommand{\F}{\mathcal F_\kappa}
\newcommand{\T}{\mathcal T}
\newcommand{\M}{\mathcal M}
\newcommand{\supp}{\operatorname{supp}}

\newcommand{\cO}{\mathcal O}
\newcommand{\cS}{\mathcal S}
\newcommand{\cA}{\mathcal A}
\newcommand{\wt}{\widetilde}

\newcommand{\norm}[1]{\left\|#1\right\|}

\newcommand{\ip}[2]{\left\langle #1,#2\right\rangle}

\title[Bilinear Dunkl H\"ormander multipliers]
{The Bilinear H\"ormander Multiplier Theorem for the Dunkl Transforms}

\author{The Anh Bui}
\address{School of Mathematical and Physical Sciences, Macquarie University, Sydney, NSW 2109, Australia}
\email{the.bui@mq.edu.au}

\author{Suman Mukherjee}
\address{Department of Mathematics, Indian Institute of Technology Bombay, Powai, Mumbai--400076, India.}
\email{sumanmukherjee822@gmail.com}


\begin{document}

\begin{abstract}
Let $N_\kappa$ be the homogeneous dimension of a Dunkl structure on
$\R^N$. We prove a bilinear H\"ormander multiplier theorem for the exponents 
$1<p_1,p_2,p<\infty$ with $1/p=1/p_1+1/p_2$. We establish that uniform
$H^s(\R^{2N})$ bounds for dyadic symbols, with $s>N_\kappa$, imply
$L^{p_1}\times L^{p_2}\to L^p$ boundedness. The proof combines
weighted $L^2$ kernel estimates, spectral localization and the
Fefferman--Stein inequality. We also obtain a Coifman--Meyer theorem
with an integer number of derivatives greater than $N_\kappa$.
\end{abstract}

\maketitle

\section{Introduction}
For any two Schwartz functions $f$ and $g$ on $\mathbb{R}^N$, bilinear Fourier multiplier operators are defined by
\[
\mathcal{T}_m(f,g)(x)=\int\int_{\mathbb R^N \times \mathbb R^N}
m(\xi,\eta)\widehat f(\xi)\widehat g(\eta)
e^{2\pi i x\cdot(\xi+\eta)}\,d\xi\,d\eta,
\]
where $m$ is a bounded function on $\mathbb{R}^N$ and is called the symbol of the bilinear multiplier. These operators play an important role in product estimates and the analysis of nonlinear PDEs. Many nonlinear PDEs, such as the Navier--Stokes equations, nonlinear wave equations, and dispersive wave models like the KdV equation, involve quadratic or bilinear terms of unknown functions. Bilinear Fourier multipliers provide the appropriate functional framework for analyzing how two waves or frequency components interact and propagate.

A fundamental problem in this theory is to find suitable conditions on $m$ that give the boundedness of $\mathcal{T}_m$ from $L^p\times L^q$ into $L^r$. In this context, Tomita \cite{Tomita} established a H\"ormander-type theorem for these operators at the $L^2$-Sobolev regularity threshold $s>N$. Readers interested in further developments and related results are referred to \cite{GrafakosHeHonzik,GrafakosMiyachiVanNguyenTomita,GrafakosMiyachiTomita,GrafakosSi,MiyachiTomita}.

Let $R$ be a reduced root system in $\R^N$, let $G$ be the associated finite
reflection group, and let $\kappa$ be a $G$-invariant multiplicity function. Also let $N_\kappa:=N+2\sum_{\alpha\in R_+}\kappa(\alpha)$ be the
homogeneous dimension of the measure. Let $\mathcal F_\kappa$ denote the Dunkl transform, $E_\kappa$ its kernel, and
$d\omega_\kappa$ the associated measure. We refer to
Section~\ref{sec:prelim} for explanations of the notation. For a bounded function $m$ on $\R^{2N}$, let us consider the bilinear Dunkl multiplier operator
\begin{equation}\label{eq:bilinear-def}
 \T_m(f,g)(x)
 =\iint_{\R^N\times\R^N}
 m(\xi,\eta)\F f(\xi)\F g(\eta)
 E_\kappa(i\xi,x)E_\kappa(i\eta,x)
 \,d\omega_\kappa(\xi)d\omega_\kappa(\eta),
\end{equation}
where $f$ and $g$ are Schwartz functions on $\mathbb R^N$. The $L^p\times L^q \to L^r$ boundedness of bilinear Dunkl multipliers has been an active area of research in recent years. In the one-dimensional case, such boundedness results were established in \cite{AmriGasmiSifi2010}. Results for radial symbols were obtained in \cite{WrobelABMVAFC,PengZhao}, while \cite{PengZhao} also considered general symbols under some restrictions on the range of exponents. The most general result was obtained by Mukherjee and Parui \cite{MukherjeeParui}, who proved a non-radial Coifman--Meyer theorem. More precisely, they showed that if
\begin{equation*}\label{eq:CM-intro}
 |\partial_\xi^\alpha\partial_\eta^\beta m(\xi,\eta)|
 \le C_{\alpha,\beta}(|\xi|+|\eta|)^{-|\alpha|-|\beta|},
 \qquad |\alpha|+|\beta|\le s,
\end{equation*}
where
\begin{equation}\label{eq:oldthreshold}
 s>2N+2\lfloor N_\kappa\rfloor+4,
\end{equation}
then $\mathcal{T}_m$ maps boundedly from $L^p\times L^q$ to $L^r$ for $1<p,q<\infty$ and $1/p+1/q=1/r$. 

Thus, the number of derivatives required for the symbol $m$ is much larger than that required in the classical setting. In this paper, we address this limitation by establishing the Dunkl analogue of Tomita's result under the condition $s>N_\kappa$. One of the main tools in Tomita's work was that the two partial transposes of the operator $\mathcal{T}_m$ are also bilinear multiplier operators with symbols $m(-\xi-\eta, \eta)$ and $m(\xi, -\xi-\eta)$. Dunkl kernels do not satisfy the usual exponential product identity, so partial transposes cannot be identified by a simple change of symbol. This leads to a substantially different and more complicated analytical framework than that used in Tomita's paper.

To state the main result, let $\Psi\in C_c^\infty(\R^{2N}\setminus\{0\})$ be such that
\begin{equation}\label{eq:Psi}
 \Psi((\xi,\eta))=1, \quad\text{if }\frac12\le |(\xi,\eta)|\le2,
 \qquad
 \supp\Psi\subseteq\left\{\frac14\le|(\xi,\eta)|\le4\right\}.
\end{equation}
For $s\geq 0$, let $\text{S}_s(m)$ denote the local Sobolev norm of $m$ of order $s$, that is,
\begin{equation*}\label{eq:Ss}
 \text{S}_s(m)
 :=\sup_{j\in\Z}
 \norm{\Psi(\cdot)m(2^j\cdot)}_{H^s(\R^{2N})},
\end{equation*}
where $H^s(\R^{2N})$ is the usual Euclidean Sobolev space. Our main theorem is the following.

\begin{theorem}\label{thm:main}
Let $s>N_\kappa$ and suppose that $m$ is a measurable function on $\R^{2N}$ and $\text{S}_s(m)<\infty$.  Let
\[
 1<p_1,p_2,p<\infty,
 \qquad
 \frac1p=\frac1{p_1}+\frac1{p_2}.
\]
Then $\T_m$ is a bounded operator from $L^{p_1}(d\omega_\kappa)\times L^{p_2}(d\omega_\kappa)$ to $L^p(d\omega_\kappa)$ with
\begin{equation}\label{eq:mainbound}
 \norm{\T_m(f,g)}_{L^p(d\omega_\kappa)}
 \le C\,\text{S}_s(m)
 \norm f_{L^{p_1}(d\omega_\kappa)}
 \norm g_{L^{p_2}(d\omega_\kappa)}.
\end{equation}
The constant depends only on $N,R,\kappa,s,p_1,p_2$ and the fixed cutoff function.
\end{theorem}
\begin{remark}
 In the statement, we do not explicitly mention that $m$ is bounded, as this follows from the condition $\text{S}_s(m)<\infty$ (see Lemma \ref{lem:cutoff} for details).
\end{remark}

The motivation for obtaining the threshold condition $s>N_\kappa$ comes from the recent work of Chang, Li, Wen, and Wu \cite{CLWW}. They established the linear Dunkl multiplier theorem under the condition $s>N_\kappa/2$. The key tool in their proof is a new weighted $L^2$ kernel estimate that holds for non-radial symbols. We can therefore apply their kernel estimate to the product root system
\[
(R\times\{0\})\cup(\{0\}\times R)\subseteq\mathbb{R}^{2N},
\]
whose homogeneous dimension is $2N_\kappa$. Restricting the product multiplier kernel to the diagonal $(x,x)$ yields the bilinear kernel and explains the threshold $s>N_\kappa$.

The main difficulty is to establish the boundedness result in the range where the input exponent is below $2$. The product-kernel estimate initially yields quadratic maximal functions. We replace these with the maximal operator $\mathcal{M}_{G,\rho}$, where $1<\rho<2$, acting on spectrally localized inputs. The additional annular factor is harmless when $\rho$ is sufficiently close to $2$. We then apply the appropriate vector-valued Fefferman--Stein inequality. For the range obtained by duality, we estimate the transposed kernels directly, without relying on a multiplier formula for their symbols.

An immediate corollary of the main theorem is the following Coifman–Meyer bilinear multiplier theorem.
\begin{corollary}\label{cor:CM}
Let $n\in\N$ satisfy $n>N_\kappa$. Suppose $m\in C^{\,n}(\R^{2N}\setminus\{0\})$ and
\begin{equation}\label{eq:CM}
 |\partial_\xi^\alpha\partial_\eta^\beta m(\xi,\eta)|
 \le A_{\alpha,\beta}(|\xi|+|\eta|)^{-|\alpha|-|\beta|}
\end{equation}
for all multi-indices $\alpha, \beta$ satisfying $|\alpha|+|\beta|\le n$.  Then, for every $1<p_1,p_2,p<\infty$ with $1/p=1/p_1+1/p_2$,
\begin{equation}\label{eq:CMbound}
 \norm{\T_m(f,g)}_{L^p(d\omega_\kappa)}
 \lesssim
 \Big(\max_{|\alpha|+|\beta|\le n}A_{\alpha,\beta}\Big)
 \norm f_{L^{p_1}(d\omega_\kappa)}\norm g_{L^{p_2}(d\omega_\kappa)}.
\end{equation}
\end{corollary}
This reduces the number of derivatives required in \cite[Theorem 7.1]{MukherjeeParui} from \eqref{eq:oldthreshold} to $n>N_\kappa$. When $\kappa=0$, Theorem~\ref{thm:main} also recovers the classical threshold $s>N$.

\begin{remark}
Theorem \ref{thm:main} and Corollary \ref{cor:CM} address the unweighted Banach range. We do not consider the case $p\leq 1$ or weighted inequalities for the operator $\mathcal{T}_m$.
\end{remark}

The paper is organized into four sections. Section~\ref{sec:prelim} contains the necessary preliminaries. Section~\ref{sec:productkernel} is devoted to the kernel and support estimates, while Section~\ref{sec:proof} contains the proofs of the main results.

\section{Dunkl preliminaries}\label{sec:prelim}

In this section, we present the basic preliminaries from Dunkl analysis needed for our purposes. We refer to \cite{Dunkl,deJeu,Rosler,ThangaveluXu} for the details.

\subsection{Dunkl operators}\label{Sec-DO}
For $\alpha\in\R^N\setminus\{0\}$, let $\sigma_\alpha$ denote the reflection with respect to the hyperplane orthogonal to $\alpha$, defined by
\[
\sigma_\alpha(x)
=x-2\frac{\ip{\alpha}{x}}{|\alpha|^2}\alpha,
\qquad x\in\R^N.
\]
A finite subset $R\subseteq\R^N\setminus\{0\}$ is called a reduced root system if $\sigma_\alpha(R)=R$ and $R\cap\R\alpha=\{\alpha,-\alpha\}$ for every $\alpha\in R$. Let $G$ be the finite reflection group generated by $\{\sigma_\alpha:\alpha\in R\}$. A multiplicity function is a map $\kappa:R\to[0,\infty)$ that is $G$-invariant.

For $1\le j\le N$, the associated Dunkl operators are defined by 
\[
T_j f(x)
=\partial_j f(x)
+\sum_{\alpha\in R_+}\kappa(\alpha)\alpha_j
\frac{f(x)-f(\sigma_\alpha x)}
{\ip{\alpha}{x}},
\qquad x\in\R^N,
\]
where $R_+$ is a fixed positive subsystem of $R$ and $\alpha_j$ denotes the $j$-th coordinate of $\alpha$. When $\kappa= 0$, the Dunkl operators reduce to the ordinary partial derivatives.

\subsection{Geometry and volume}\label{Sec-GV}

We use the standard Dunkl measure $d\omega_\kappa(x)=c_\kappa w_\kappa(x)\,dx$, where
\begin{equation*}
 w_\kappa(x):=\prod_{\alpha\in R_+}|\ip{\alpha}{x}|^{2\kappa(\alpha)} 
 \end{equation*}
 and
 \begin{equation*}
c_\kappa ^{-1}= \int_{\mathbb{R}^N}
e^{-\frac{|x|^2}{2}} w_\kappa(x)\,dx.
\end{equation*}
Its homogeneous dimension is $N_\kappa=N+2\gamma_\kappa$, where $\gamma_\kappa:=\sum_{\alpha\in R_+}\kappa(\alpha)$.

For $x,y\in\R^N$, the orbit distance is defined by 
\begin{equation*}\label{eq:orbitdistance}
 d_G(x,y)=\min_{\sigma\in G}|x-\sigma(y)|.
\end{equation*}
For a Euclidean ball $B(x,r)$ let
\begin{equation*}\label{eq:orbitball}
 \cO(B(x,r)):=\bigcup_{\sigma\in G}B(\sigma(x),r)
 =\{y:d_G(x,y)<r\}.
\end{equation*}
We use the notation $V(x,r)=\omega_\kappa(B(x,r))$ and $V_G(x,r)=\omega_\kappa(\cO(B(x,r)))$. Since $G$ is finite and the measure $d\omega_\kappa$ is $G$-invariant,
\begin{equation}\label{eq:VGcomp}
 V(x,r)\le V_G(x,r)\le |G|\,V(x,r).
\end{equation}
The standard volume estimate is given by
(see, e.g., \cite{AnkerDziubanskiHejna,BuiHA})
\begin{equation*}\label{eq:volume}
 V(x,r)\asymp r^N\prod_{\alpha\in R_+}
 \bigl(|\ip{\alpha}{x}|+r\bigr)^{2\kappa(\alpha)}.
\end{equation*}
Consequently, the measure $d\omega_\kappa$ is doubling. Moreover, we have
\begin{equation}\label{eq:doubling}
 V_G(x,\lambda r)\lesssim \lambda^{N_\kappa} V_G(x,r),
 \qquad \lambda\ge1,
\end{equation}
and
\begin{equation}\label{eq:volumeW}
 V(x,r)\asymp r^{N_\kappa}W_\kappa(r^{-1}x),
\end{equation}
where
\[W_\kappa(u):=\prod_{\alpha\in R_+}(1+|\ip{\alpha}{u}|)^{2\kappa(\alpha)}.\]

\subsection{The Dunkl transform}\label{Sec-DT}
The Dunkl kernel $E_\kappa(x,y)$ is the unique analytic solution of the system
\[
T_jE_\kappa(\cdot,y)(x)=y_jE_\kappa(x,y),
\qquad 1\le j\le N,
\]
with the initial condition $E_\kappa(0,y)=1$ (see \cite{Dunkl1991}). The Dunkl kernel admits a unique holomorphic extension to $\mathbb C^N\times\mathbb C^N$, which we denote by the same symbol $E_\kappa$. The Dunkl kernel generalises the exponential function $e^{\ip{x}{y}}$ and satisfies the following properties:
$E_\kappa(x,y)=E_\kappa(y,x)$, $E_\kappa(\sigma(x),\sigma(y))=E_\kappa(x,y)$ for $\sigma\in G$, $E_\kappa(\lambda x,y)=E_\kappa(x,\lambda y)$ for $\lambda\in\mathbb C$, and $E_\kappa(x,0)=1$. Moreover, for $x,y\in\mathbb R^N$, $|E_\kappa(ix,y)|\le 1$. When $\kappa=0$, the Dunkl operators reduce to the ordinary partial derivatives and $E_0(x,y)=e^{\ip{x}{y}}$.

The Dunkl transform of a function $f \in L^1(\mathbb R^N,d\omega_\kappa)$ is defined by
\begin{equation}\label{eq:dunkl-transform}
\mathcal F_\kappa f(\xi)
=\int_{\mathbb R^N}f(x)E_\kappa(-i\xi,x)\,
d\omega_\kappa(x),
\qquad \xi\in\mathbb R^N.
\end{equation}
If $f, \mathcal{F}_kf \in L^1(\mathbb R^N,d\omega_\kappa)$, the inverse transform is given by
\begin{equation*}\label{eq:inverse-dunkl-transform}
f(x)
=\int_{\mathbb R^N}\mathcal F_\kappa f(\xi)
E_\kappa(i\xi,x)\,d\omega_\kappa(\xi).
\end{equation*}
The Dunkl transform enjoys the following fundamental properties.

\begin{enumerate}[label=(\roman*)]
\item  If $f\in L^1(\mathbb R^N,d\omega_\kappa)$, then
\[
\|\mathcal F_\kappa f\|_{L^\infty(\mathbb R^N)}
\le \|f\|_{L^1(d\omega_\kappa)}.
\]

\item For $f\in  L^1(\mathbb R^N,d\omega_\kappa)\cap L^2(\mathbb R^N,d\omega_\kappa)$,
\[
\|\mathcal F_\kappa f\|_{L^2(d\omega_\kappa)}
=\|f\|_{L^2(d\omega_\kappa)}.
\]
Consequently, $\mathcal F_\kappa$ extends to a unitary operator on $L^2(\mathbb R^N,d\omega_\kappa)$.
 \item The transform $\mathcal F_\kappa$ maps the Schwartz space $\cS(\R^N)$ into itself.
\item For $f\in L^1(\mathbb R^N,d\omega_\kappa)\cap L^2(\mathbb R^N,d\omega_\kappa)$,
\[
\mathcal F_\kappa^2f(x)=f(-x).
\]

\item For $f\in \cS(\R^N)$,
\[
\mathcal F_\kappa(T_jf)(\xi)
=i\xi_j\mathcal F_\kappa f(\xi),
\qquad 1\le j\le N.
\]

\item  For $t>0$, define $f_t(x)=f(tx)$. Then
\[
\mathcal F_\kappa f_t(\xi)
=t^{-N_\kappa}\mathcal F_\kappa f(\xi/t).
\]

\item  When $\kappa=0$, the weight satisfies $w_0(x)=1$ and the Dunkl kernel becomes $E_0(x,y)=e^{\ip{x}{y}}$. Thus the Dunkl transform reduces to the Fourier transform with the normalization determined by $c_0$.
\end{enumerate}
For brevity, throughout the rest of the paper we write $\|\cdot\|_q=\|\cdot\|_{L^q(d\omega_\kappa)}$ whenever no confusion can arise.
\subsection{Dunkl translation and convolution}

The Dunkl translation $\tau_x^\kappa f$ of a function $f\in L^2(\mathbb{R}^N,d\omega_\kappa)$ is defined in terms of the
Dunkl transform by
\[
\mathcal{F}_\kappa(\tau_x^\kappa f)(y)
=E_\kappa(ix,y)\mathcal{F}_\kappa f(y).
\]
Since $|E_\kappa(ix,y)|\le 1$, the above formula defines
$\tau_x^\kappa$ as a bounded operator on
$L^2(\mathbb{R}^N,d\omega_\kappa)$. For
$f\in\mathcal{S}(\mathbb{R}^N)$, it has the pointwise
representation
\[
\tau_x^\kappa f(y)
=\int_{\mathbb{R}^N}
E_\kappa(ix,\xi)E_\kappa(iy,\xi)
\mathcal{F}_\kappa f(\xi)\,d\omega_\kappa(\xi).
\]
For $f,g\in L^2(\mathbb{R}^N,d\omega_\kappa)$, the
Dunkl convolution $f*_\kappa g$ is defined by
\begin{equation}\label{Dunkl conv formula}
 f*_\kappa g(x)
=\int_{\mathbb{R}^N}
f(y)\tau_x^\kappa g(-y)\,d\omega_\kappa(y).   
\end{equation}
For a reasonable class of functions, the Dunkl convolution satisfies the following properties, analogous to those of the usual convolution:
\[f*_\kappa g(x)=g*_\kappa f(x);\qquad \mathcal{F}_\kappa (f*_\kappa g)(\xi)
    =\mathcal{F}_\kappa f(\xi)\mathcal{F}_\kappa g(\xi).\]
For further details, see \cite{ThangaveluXu}.

\subsection{The orbit maximal operator}

For a locally integrable function $f$, we define the orbit maximal operator as 
\begin{equation*}\label{eq:MG}
 \M_Gf(x)=\sup_{r>0}\frac1{V_G(x,r)}
 \int_{\cO(B(x,r))}|f(y)|\,d\omega_\kappa(y).
\end{equation*}
It is easy to see that 
\begin{equation}\label{maxi-maxi com}
\M_Gf(x) \lesssim \sum\limits_{\sigma \in G}\M f(\sigma(x)),    
\end{equation}
where $\M$ denotes the maximal operator on the space of homogeneous type $(\R^d, |\cdot|, d\omega_\kappa)$. Since the group $G$ is finite and the measure $d\omega_\kappa$ is $G$-invariant, the orbit maximal operator $\M_G$ is bounded on $L^p(d\omega_\kappa)$ for $1<p\le\infty$.

For $1<\rho<\infty$, we also define the following maximal operator: 
\[\M_{G,\rho}f=\big[\M_G(|f|^\rho)\big]^{1/\rho}.
\]
We next prove the following vector-valued inequalities for the operators $\M_G$ and $\M_{G,\rho}$.
\begin{lemma}\label{lem:FSsum}
If $1<p, q<\infty$ and $\{u_j\}$ is a finite family of functions, then
\begin{equation*}\label{eq:FSsum}
 \left\|\left(\sum_j[\M_G u_j]^p\right)^{1/p}\right\|_q
 \lesssim
 \left\|\left(\sum_j|u_j|^p\right)^{1/p}\right\|_q.
\end{equation*}
Moreover, if $1<\rho<\min\{2,\widetilde{q}\}$, then
\begin{equation}\label{eq:M2vector}
 \left\|\left(\sum_j[\M_{G,\rho}u_j]^2\right)^{1/2}\right\|_{\widetilde{q}}
 \lesssim
 \left\|\left(\sum_j|u_j|^2\right)^{1/2}\right\|_{\widetilde{q}}.
\end{equation}
\end{lemma} 
\begin{proof}
In view of \eqref{maxi-maxi com}, the first estimate follows from the Fefferman--Stein vector-valued maximal inequality on the space of homogeneous type $(\mathbb{R}^d, |\cdot|, d\omega_\kappa)$; see
\cite[Theorem 1.2]{GrafakosLiuYang}. Taking $q=\widetilde{q}/\rho$ and $p=2/\rho$ in the first inequality gives the second inequality.
\end{proof}

\subsection{Littlewood--Paley theory} 

The Littlewood--Paley theory is well known in the Dunkl setting; see, for example, \cite[Corollary 4.2]{DaiWang}. Some related results have also been established in \cite{BuiHA,BuiMukherjee,DaiYe,MukherjeeParui}. We explicitly state this result in the following lemma, which will be used later in the paper.
\begin{lemma}\label{eq:psi}
Let $\psi\in C_c^\infty(\R^N)$ be a nonnegative radial function such that
\begin{equation*}
 \supp\psi\subseteq\{\tfrac12\le|\xi|\le2\}.
\end{equation*}
For $j \in \Z$, let $P_j$ be the projection operator given by
\[
 P_jf=\psi(2^{-j}D_\kappa)f:=\F^{-1}(\psi(2^{-j}\cdot)\F f).
\]
Then for $1<p<\infty$,   
\[\norm{\Big(\sum_j|P_jf|^2\Big)^{1/2}}_{L^p(d\omega_\kappa)}
 \lesssim \norm f_{L^p(d\omega_\kappa)}.\]
 If, in addition,
\begin{equation*}
 \sum_{j\in\Z}\psi(2^{-j}\xi)=1,\quad \xi\ne0.
\end{equation*}
 then for $1<p<\infty$,   
\[\norm{\Big(\sum_j|P_jf|^2\Big)^{1/2}}_{L^p(d\omega_\kappa)}
 \asymp \norm f_{L^p(d\omega_\kappa)}.\]
\end{lemma}
We also need a Littlewood--Paley type inequality for the maximal operator, which we prove below in the next lemma. For the proof, we first recall a radial multiplier kernel estimate. 

Let $r>0$, $\vartheta\in C_c^\infty(\R^N)$ be a radial function, and let
$K_{\vartheta,r}$ be the kernel of the operator $\vartheta(rD_\kappa)$.
Then the radial multiplier kernel estimate in 
\cite[Lemma~2.5]{BuiHA} gives, for any $A>0$,
\begin{equation}\label{eq:radialkernel}
 |K_{\vartheta,r}(x,y)|
 \lesssim
 \frac{1}{V_G(x,r)}\left(1+\frac{d_G(x,y)}{r}\right)^{-A}.
\end{equation}

\begin{lemma}\label{lem:lowmax}
Let $\varphi\in C_c^\infty(\R^N)$ be a radial function.  If $Q_j=\varphi(2^{-j}D_\kappa)$, then 
\begin{equation}\label{eq:lowpoint}
 \sup_{j\in\Z}|Q_jf(x)|\lesssim \M_Gf(x).
\end{equation}
Consequently, for $2<q<\infty$ we have
\begin{equation*}\label{eq:lowM2}
 \norm{\sup_j\M_{G,2}(Q_jf)}_{L^q(d\omega_\kappa)}
 \lesssim \norm f_{L^q(d\omega_\kappa)}.
\end{equation*}
\end{lemma}
\begin{proof}
The first inequality follows from \eqref{eq:radialkernel} and a standard annular decomposition argument. Now using the first inequality, we have
\[
 \sup_j\M_{G,2}(Q_jf)
 \le \big[\M_G((\sup_j|Q_jf|)^2)\big]^{1/2}
 \lesssim \big[\M_G((\M_G f)^2)\big]^{1/2}.
\]
Hence, the second inequality follows by applying the boundedness of the maximal operator twice, since $q/2>1$.
\end{proof}

We next establish a technical lemma that will be used later in proving some kernel estimates.
\begin{lemma}\label{lem:local-L2}
Let $1<\rho<2$ and define
\[
 \delta_\rho=N_\kappa\left(\frac1\rho-\frac12\right).
\]
Also, let $t>0$ and $\supp\F u\subseteq B(0,C_0/t)$ for some $C_0>0$. Then, for $R\ge t$, we have
\begin{equation}\label{eq:local-L2}
\left(\frac1{V_G(x,R)}\int_{\cO(B(x,R))}|u(y)|^2\,d\omega_\kappa(y)\right)^{1/2}
 \lesssim \left(\frac Rt\right)^{\delta_\rho}\M_{G,\rho}u(x).
\end{equation}
For a general function $u$ without any support assumption on $\F u$,
\begin{equation*}
\left(\frac1{V_G(x,R)}\int_{\cO(B(x,R))}|u(y)|^2\,d\omega_\kappa(y)\right)^{1/2}
 \lesssim \M_{G,2}u(x).
\end{equation*}
\end{lemma}

\begin{proof}
Let $\eta\in C_c^\infty(\R^N)$ be a radial function such that $\eta=1$ on $B(0,C_0)$. Then we get $u=\eta(tD_\kappa)u$. Now, using \eqref{eq:radialkernel} we obtain
\[
|u(y)|\lesssim\sum_{\ell\ge0}2^{-\ell(A-N_\kappa)}
 \frac1{V_G(y,2^\ell t)}
 \int_{\cO(B(y,2^\ell t))}|u(z)|\,d\omega_\kappa(z).
\]
Let us consider $y\in\cO(B(x,R))$. Then, using the orbit triangle inequality and the doubling property of the measure, we have
\[
 \cO(B(y,2^\ell t))\subseteq\cO(B(x,C(R+2^\ell t)))
\]
and 
\[
 \frac{V_G(x,C(R+2^\ell t))}{V_G(y,2^\ell t)}
 \lesssim\left(1+\frac{R}{2^\ell t}\right)^{N_\kappa}.
\]
Therefore, applying H\"older's inequality and using these facts, we obtain
\begin{align*}
|u(y)|&\lesssim\sum_{\ell\ge0}2^{-\ell(A-N_\kappa)}\left(1+\frac{R}{2^\ell t}\right)^{N_\kappa/\rho}\M_{G,\rho}u(x).
\end{align*}
By taking $A>N_\kappa+N_\kappa/\rho$ and using the fact that $R\geq t$, we conclude that
\begin{equation*}\label{eq:bandlimited-sup}
 \sup_{y\in\cO(B(x,R))}|u(y)|
 \lesssim\left(\frac Rt\right)^{N_\kappa/\rho}\M_{G,\rho}u(x).
\end{equation*}
Combining the last estimate with the definition of $\M_{G,\rho}$, we obtain
\begin{align*}
 \frac1{V_G(x,R)}\int_{\cO(B(x,R))}|u|^2\,d\omega_\kappa
 &\le \left(\sup_{\cO(B(x,R))}|u|\right)^{2-\rho}
 \frac1{V_G(x,R)}\int_{\cO(B(x,R))}|u|^\rho\,d\omega_\kappa\\
 &\lesssim\left(\frac Rt\right)^{N_\kappa(2-\rho)/\rho}
 [\M_{G,\rho}u(x)]^2.
\end{align*}
Taking the square root of both sides gives \eqref{eq:local-L2}.

Finally, the estimate for general functions follows directly from the definition of the maximal function $\M_{G,2}$.
\end{proof}

\subsection{A bilinear complex interpolation lemma}

We next state a bilinear complex interpolation lemma. For the proof, we refer to \cite[Theorem~4.4.1]{BerghLofstrom}.

\begin{lemma}\label{lem:bilinear-interpolation}
Let $\T$ be a bilinear operator on simple functions, and assume that, for $j=0,1$,
\[
 \norm{\T(f,g)}_{r_j}\le C_j\norm f_{p_j}\norm g_{q_j},
 \qquad 1<p_j,q_j,r_j<\infty.
\]
For $0<\theta<1$, let us define
\[
 \frac1{p_\theta}=\frac{1-\theta}{p_0}+\frac\theta{p_1},\quad
 \frac1{q_\theta}=\frac{1-\theta}{q_0}+\frac\theta{q_1},\quad
 \frac1{r_\theta}=\frac{1-\theta}{r_0}+\frac\theta{r_1}.
\]
Then we have
\begin{equation*}\label{eq:bilinear-interp}
 \norm{\T(f,g)}_{r_\theta}
 \le C_0^{1-\theta}C_1^\theta
 \norm f_{p_\theta}\norm g_{q_\theta}.
\end{equation*}
\end{lemma}

\section{Kernel estimates and frequency support}\label{sec:productkernel}

In this section, we establish the kernel estimates on a fixed annulus that are needed for the proof of the main theorem.

\subsection{The product Dunkl setup}

Let $\wt R \subseteq\mathbb{R}^{2N}$ be given by
\begin{equation}\label{eq:productroot}
 \wt R=(R\times\{0\})\cup(\{0\}\times R).
\end{equation}
Then $\wt R$ is a root system on $\R^{2N}$, and the associated finite reflection group is $\wt G=G\times G$. We also define the multiplicity function $\widetilde{\kappa}: \wt R \to [0, \infty)$ by $\widetilde{\kappa}=(\kappa,\kappa)$. Then the corresponding measure and the Dunkl kernel split as follows
\begin{align}\label{eq:productfactor}
\begin{split}
d\omega_{\wt\kappa}((\xi,\eta))
&=d\omega_\kappa(\xi)\,d\omega_\kappa(\eta),\\
E_{\wt\kappa}((z_1,z_2),(\xi,\eta))
&=E_\kappa(z_1,\xi)\,E_\kappa(z_2,\eta).\end{split}
\end{align}
Also, the homogeneous dimension of the measure $d\omega_{\wt\kappa}$ is $2N_\kappa$ and the orbit distance of $(x_1, x_2)$ and $(y_1, y_2)$ is given by
\begin{equation}\label{eq:productdist}
 d_{\wt G}((x_1,x_2),(y_1,y_2))
=\big(d_G(x_1,y_1)^2+d_G(x_2,y_2)^2\big)^{1/2}.
\end{equation}

Let $a$ be a compactly supported function in $\R^{2N}$.  Then the kernel of the multiplier $a(D_{\wt\kappa})$ is given by
\begin{equation*}\label{eq:productkernel}
 \wt K_a((x_1, x_2), (y_1, y_2))
 =\int_{\R^{2N}}a((\xi, \eta))
 E_{\wt\kappa}(i\,(\xi, \eta), (x_1, x_2))E_{\wt\kappa}(-i\,(\xi, \eta),(y_1, y_2))
 \,d\omega_{\wt\kappa}((\xi, \eta)).
\end{equation*}
Thus, if $K_a$ is the bilinear kernel associated with $a$, then, by \eqref{eq:productfactor}, we have
\[K_a(x, y_1, y_2))=\wt K_a((x, x), (y_1, y_2)).\]
We also define the quantity $D_x(y,z)$ by
\begin{equation*}\label{eq:Dx}
D_x(y,z)=\big(d_G(x,y)^2+d_G(x,z)^2\big)^{1/2}.
\end{equation*}
With the above discussion in mind, we next prove the following lemma concerning kernel estimates, which is similar to \cite[Lemma 4.4]{CLWW}.

\begin{proposition}\label{prop:kernel}
Let $\cA\subseteq\R^{2N}\setminus\{0\}$ be compact, let $s>N_\kappa$, and let $a\in H^s(\R^{2N})$ be supported in $\cA$.  For $r>0$,  define $a_r(\xi,\eta)=a(r\xi,r\eta)$, and let $K_{a,r}(x,y,z)$ be the bilinear kernel associated with $a_r$. Then we have
\begin{equation}\label{eq:scaledkernel}
 V_G(x,r)\left[
 \iint_{\R^{2N}}
 \Big(1+\frac{D_x(y,z)}r\Big)^{2s}
 |K_{a,r}(x,y,z)|^2
 \,d\omega_\kappa(y)d\omega_\kappa(z)
 \right]^{1/2}
 \lesssim_s \norm a_{H^s(\R^{2N})}.
\end{equation}
The same estimate holds when $a$ is replaced by any function obtained from $a$ by the action of an element of $G\times G$ or by taking its complex conjugate.
\end{proposition}

\begin{proof}
The Euclidean dimension of $\R^{2N}$ is $2N$, and since
$s>N_{\kappa}\geq (2N)/2$, applying the first-variable-fixed estimate in \cite[Lemma 4.4]{CLWW} on $\R^{2N}$, we obtain
\begin{equation}\label{eq:unitproduct}
 W_{\wt\kappa}(x,x)^{1/2}
 \norm{(1+d_{\wt G}((x,x),\cdot))^s
 \wt K_a((x,x),\cdot)}_{L^2(d\omega_{\wt\kappa})}
 \lesssim_s \norm a_{H^s}.
\end{equation}
From \eqref{eq:productfactor}, we get $W_{\wt\kappa}(x,x)
 =W_\kappa(x)^2$, and by \eqref{eq:volumeW}, we get
$W_\kappa(x)\asymp V(x,1)\asymp V_G(x,1)$.
Thus, keeping \eqref{eq:productdist} in mind, this gives the proof of
\eqref{eq:scaledkernel} for $r=1$.

We now prove the estimate for any $r>0$ by using scaling. If $K_{a,r}$ is the kernel of $a(r\cdot)$, then, by homogeneity of the Dunkl measure, we have
\begin{equation*}\label{eq:kernelscale}
 K_{a,r}(x,y,z)
 =r^{-2N_\kappa}\wt K_a\big((r^{-1}x,r^{-1}x),(r^{-1}y,r^{-1}z)\big).
\end{equation*}
Therefore, using \eqref{eq:unitproduct}, we get
\begin{align*}
 &\left[
 \iint\Big(1+\frac{D_x(y,z)}{r}\Big)^{2s}
 |K_{a,r}(x,y,z)|^2\,d\omega_\kappa (y)d\omega_\kappa (z)
 \right]^{1/2}
 \\
 &\qquad=r^{-N_\kappa}
 \left[
 \iint\Big(1+D_{r^{-1}x}(y,z)\Big)^{2s}
 |\wt K_a((r^{-1}x,r^{-1}x),(y,z))|^2
 \,d\omega_\kappa(y)d\omega_\kappa(z)
 \right]^{1/2}
 \\
 &\qquad\lesssim
 r^{-N_\kappa}W_\kappa(r^{-1}x)^{-1}\norm a_{H^s}.
\end{align*}
Now from \eqref{eq:volumeW} and \eqref{eq:VGcomp},
\[
 r^{-N_\kappa}W_\kappa(r^{-1}x)^{-1}
 \asymp V(x,r)^{-1}
 \asymp V_G(x,r)^{-1}.
\]
This completes the proof of \eqref{eq:scaledkernel} for any $r>0$. 

The invariance under $G\times G$ and conjugation is also established in \cite[Lemma 4.4]{CLWW}, and hence can be proved in a similar way.
\end{proof}

\subsection{Cutoff independence}

We use the following standard property of cutoff independence.

\begin{lemma}\label{lem:cutoff}
Let $s\ge0$ and suppose that $S_s(m)<\infty$ for some cutoff function $\Psi\in C_c^\infty(\R^N \setminus\{0\})$ satisfying \eqref{eq:Psi}.  If $\Theta\in C_c^\infty(\R^{2N}\setminus\{0\})$ is another cutoff function, then
\begin{equation*}\label{eq:cutoffind}
\sup_{j\in\Z}\norm{\Theta(\cdot)m(2^j\cdot)}_{H^s(\R^{2N})}
 \lesssim_{s,\Theta,\Psi} S_s(m).
\end{equation*}
In particular, if $s>N$, then $m$ is essentially bounded on $\R^{2N}\setminus\{0\}$ and
\begin{equation*}\label{eq:mbounded}
 \norm m_{L^\infty(\R^{2N})}\lesssim S_s(m).
\end{equation*}
\end{lemma} 
This result is well known and, in fact, follows from the well known finite-overlap argument for
smooth dyadic cutoff functions and the embedding
$H^s(\R^{2N})\hookrightarrow L^\infty(\R^{2N})$ when $s>N$;
see, for instance, \cite[Lemma 3]{GrafakosSi}.

\subsection{Pointwise estimate for a dyadic piece}\label{sec:dyadicpointwise}

The next proposition converts Proposition \ref{prop:kernel} into the pointwise estimate needed for the proof of the main theorem.

\begin{proposition}\label{prop:pointwise}
Let $s>N_\kappa$, let $r>0$, and let $a\in H^s(\R^{2N})$ be supported in a fixed compact set $\cA\subseteq \R^{2N}\setminus\{0\}$.  Also, let $T_{a,r}$ be the bilinear multiplier whose symbol is $a(r\xi,r\eta)$.  Then, for $f,g\in\cS(\R^N)$,
\begin{equation}\label{eq:pointwise}
 |T_{a,r}(f,g)(x)|
 \lesssim \norm a_{H^s}
 \M_{G,2}f(x)\M_{G,2}g(x),
\end{equation}
where the constant is independent of $r$. Moreover, let
$\rho_1,\rho_2\in\{\rho,2\}$ for some $1<\rho<2$. Then
\begin{equation}\label{eq:pointwise-rho}
  |T_{a,r}(f,g)(x)|\lesssim\|a\|_{H^s}
 \M_{G,\rho_1}f(x)\M_{G,\rho_2}g(x),   \end{equation}
where $\rho_j=\rho$ if the corresponding function is spectrally supported in
$B(0,C_0/r)$, provided that $s>N_\kappa+\delta_{\rho_1}+\delta_{\rho_2}$,
where $\delta_2=0$ and $\delta_\rho$ is defined in Lemma~\ref{lem:local-L2}.
\end{proposition}

\begin{proof}
Let $B_\ell:=\cO(B(x,2^{\ell+1}r))\subseteq \R^N$ and define the subsets of $\R^{2N}$ by
\[
 A_0=\{(y,z):D_x(y,z)<2r\},
\]
\[
 A_\ell=\{(y,z):2^\ell r\le D_x(y,z)<2^{\ell+1}r\},
 \qquad \ell\ge1.
\]
Recall that $K_{a,r}(x,y,z)$ is the bilinear kernel of $a(r\xi,r\eta)$.  Then, using Cauchy--Schwarz inequality,
\begin{equation}\label{eq:annulusCS}
 \iint_{A_\ell}|K_{a,r}(x,y,z)f(y)g(z)|\,d\omega_\kappa (y)d\omega_\kappa (z)
 \le
 \norm{K_{a,r}(x,\cdot,\cdot)}_{L^2(A_\ell)}
 \norm{f\otimes g}_{L^2(A_\ell)}.
\end{equation}
Now Proposition \ref{prop:kernel} gives
\begin{equation}\label{eq:kernelannulus}
 \norm{K_{a,r}(x,\cdot,\cdot)}_{L^2(A_\ell)}
 \lesssim
 \frac{\norm a_{H^s}}{V_G(x,r)}2^{-\ell s},
 \qquad \ell\ge0.
\end{equation}
Also, since $A_\ell\subseteq B_\ell\times B_\ell$, we get
\begin{align}
 \norm{f\otimes g}_{L^2(A_\ell)}
 &\le \norm f_{L^2(B_\ell)}\norm g_{L^2(B_\ell)}\notag\\
 &\le V_G(x,2^{\ell+1}r)
 \M_{G,2}f(x)\M_{G,2}g(x).\label{eq:inputannulus}
\end{align}
Thus, combining \eqref{eq:annulusCS}--\eqref{eq:inputannulus}, using \eqref{eq:doubling}, and noting that $s>N_\kappa$, we obtain
\begin{align*}
 |T_{a,r}(f,g)(x)|& \le  \sum_{\ell \ge0}\iint_{A_\ell}|K_{a,r}(x,y,z)f(y)g(z)|\,d\omega_\kappa (y)d\omega_\kappa (z)\\
 &\lesssim \norm a_{H^s}\M_{G,2}f(x)\M_{G,2}g(x)
 \sum_{\ell \ge0}2^{-\ell(s-N_\kappa)}\\
 &\lesssim_s \norm a_{H^s}\M_{G,2}f(x)\M_{G,2}g(x).
\end{align*}

For the second estimate, let $\delta_j=\delta_{\rho_j}$, as in Lemma \ref{lem:local-L2}. By that lemma, the last factor in \eqref{eq:inputannulus} can instead be bounded by
\[
 \|f\otimes g\|_{L^2(A_\ell)}
 \lesssim V_G(x,2^{\ell+1}r)
 2^{\ell(\delta_1+\delta_2)}
 \M_{G,\rho_1}f(x)\M_{G,\rho_2}g(x).
\]
Therefore, in this case, we obtain
\begin{equation*}
 |T_{a,r}(f,g)(x)|
\lesssim\|a\|_{H^s}\M_{G,\rho_1}f(x)\M_{G,\rho_2}g(x).
\end{equation*}
Indeed, the resulting series becomes $\sum_{\ell\ge0}2^{-\ell(s-N_\kappa-\delta_1-\delta_2)}$, which converges since $s>N_\kappa+\delta_1+\delta_2$.
\end{proof}

\begin{remark}\label{rem:why2}
The quadratic maximal functions in \eqref{eq:pointwise} come from the $L^2$ kernel estimate.  The localized estimate \eqref{eq:pointwise-rho} lets us use a power $\rho<2$, which is essential for the valid vector-valued Fefferman--Stein inequality. We next prove the same improvement for both kernel transposes.
\end{remark}

\subsection{Mixed kernel estimates and partial transposes}\label{sec:transpose}
We will now estimate the kernels of the transpose operators directly, without identifying their symbols. For this, we first prove an estimate for the kernels on a compact spectral set.

For $\sigma\in G$ and a compactly supported function $b$, we define the kernel
\begin{equation*}\label{eq:Kgcompact}
 \mathcal K_{\sigma}[b](x,y)
 =\int_{\R^N}b(\xi)
 E_\kappa(i\xi,x)E_\kappa(-i\sigma(y),\xi)\,d\omega_\kappa(\xi).
\end{equation*}
\begin{proposition}\label{prop:compact-onevar}
Let $K\subseteq\R^N$ be compact and let $s\ge0$.  Then, there exists a constant $C_{K,s}$ such that, for every $b\in H^s(\R^N)$ supported in $K$ and every $\sigma\in G$,
\begin{equation}\label{eq:compact-onevar}
 W_\kappa(y)^{1/2}
 \norm{(1+d_G(\cdot,y))^s\mathcal K_{\sigma}[b](\cdot,y)}_{L^2(d\omega_\kappa)}
 \le C_{K,s}\norm b_{H^s(\R^N)}.
\end{equation}
The same estimate also holds when the two spatial variables are interchanged. In particular, the result is also valid when $K$ contains the origin.
\end{proposition}

\begin{proof}
This is proved in \cite[Lemma 4.4]{CLWW} under the assumption that $K$ does not contain the origin. We will prove that the result also holds when $K$ contains the origin.

Let $\mathcal W = \bigcup_{\alpha \in R^+} \alpha^\perp$. For a compact annulus $\mathcal A \subseteq \R^N \setminus\{0\}$, \cite[Proposition 1.2]{CLWW} gives, for $|\nu|\le1$,
\begin{equation}\label{eq:joint-annulus}
 w_\kappa(\xi)^{1/2}W_\kappa(y)^{1/2}
 |\partial_y^\nu E_\kappa(i\xi,y)|\le C_{\mathcal A,\nu},
 \qquad \xi\in\mathcal A\setminus\mathcal W.
\end{equation}
We first show that the same estimate holds for $\xi$ in a fixed compact ball.  Let $\xi=t\theta$, where $|\theta|=1$, $0<t\le R$. For any multi-index $\nu$, homogeneity of the Dunkl kernel gives
\[
 \partial_y^\nu E_\kappa(i t\theta,y)
 =t^{|\nu|}(\partial^\nu E_\kappa)(i\theta,t y).
\]
Also, for $0<t\le1$, we have
\begin{equation*}\label{eq:W-scale}
 t^{\gamma_\kappa}W_\kappa(y)^{1/2}
 \le W_\kappa(t y)^{1/2}.
\end{equation*}
Consequently, applying \eqref{eq:joint-annulus} on a fixed annulus containing the unit sphere gives
\[
 w_\kappa(t\theta)^{1/2}W_\kappa(y)^{1/2}
 |\partial_y^\nu E_\kappa(i t\theta,y)|
 \lesssim t^{|\nu|}\le1,
 \qquad 0<t\le1.
\]
For $1\le t\le R$ the same conclusion follows by applying \eqref{eq:joint-annulus} on one fixed annulus containing $\{1\le|\xi|\le R\}$.  Thus
\begin{equation}\label{eq:joint-compact}
 \sup_{\xi\in (K\setminus\{0\})\setminus\mathcal W,\,y\in\R^N}
 w_\kappa(\xi)^{1/2}W_\kappa(y)^{1/2}
 |\partial_y^\nu E_\kappa(i\xi,y)|<\infty.
\end{equation}
Note that the set $\mathcal W\cup\{0\}$ has Lebesgue measure zero.

For a function $u$ supported in a fixed compact neighbourhood $K_1$ of the $G$-orbit of $K$, Plancherel and \eqref{eq:joint-compact} give
\begin{equation}\label{eq:base-compact}
 W_\kappa(y)^{1/2}\norm{\mathcal K_{\sigma}[u](\cdot,y)}_{L^2(d\omega_\kappa)}
 \lesssim \norm u_{L^2(d\xi)}.
\end{equation}
Indeed, after applying the Dunkl transform in the $x$ variable, the square of the left side is bounded by a constant times
\[
 \int_{K_1}|u(\xi)|^2\,d\xi,
\]
since the other terms are bounded using \eqref{eq:joint-compact}.

To complete the proof, let us define the divided difference
\[
 \delta_\alpha u(\xi)=
 \frac{u(\xi)-u(\sigma_\alpha\xi)}{\ip\alpha\xi}, \qquad \alpha \in R^{+}
\]
with its smooth extension across $\alpha^\perp$.  Then the Dunkl product rule gives
\begin{equation}\label{eq:moment-identity}
 (x_j- \sigma(y)_j)\mathcal K_\sigma[u](x,y)
 =i\mathcal K_{\sigma}[\partial_j u](x,y)
 +i\sum_{\alpha\in R_+}\kappa(\alpha)\alpha_j
 \mathcal K_{\sigma_\alpha\circ\, \sigma}[\delta_\alpha u](x,y).
\end{equation}
Clearly, the divided difference satisfies
\begin{equation}\label{eq:delta-est}
 \norm{\delta_\alpha u}_{H^t}\lesssim\norm u_{H^{t+1}},
 \qquad t\ge0.
\end{equation}
Iterating \eqref{eq:moment-identity} and using that $\sigma_\alpha$ permutes the elements of the finite group $G$, one obtains, for every integer $n\ge0$,
\begin{equation}\label{eq:moment-iterate}
 d_G(x,y)^n|\mathcal K_\sigma[u](x,y)|
 \lesssim
 \sum_{\wt \sigma\in G}\sum_{\mathcal D\in\mathscr D_n}
 |\mathcal K_{\wt \sigma}[\mathcal D u](x,y)|,
\end{equation}
where each $\mathcal D$ is a composition of ordinary derivatives and divided differences and $\mathscr D_n$ is a finite family of such  compositions of order at most $n$. Repeated use of \eqref{eq:delta-est} then gives
\begin{equation*}\label{eq:D-est}
 \sum_{\mathcal D\in\mathscr D_n}\norm{\mathcal D u}_{L^2(d\xi)}
 \lesssim\norm u_{H^n}.
\end{equation*}
The supports of all $\mathcal D u$ stay in the fixed compact set $K_1$.  Applying \eqref{eq:base-compact} to \eqref{eq:moment-iterate}, and repeating the same argument for all powers $0\le q\le n$, yields
\begin{equation}\label{eq:integer-compact}
 W_\kappa(y)^{1/2}
 \norm{(1+d_G(\cdot,y))^n\mathcal K_\sigma[u](\cdot,y)}_{L^2(d\omega_\kappa)}
 \lesssim\norm u_{H^n}.
\end{equation}

Let us now consider $s=n+\theta$, where $n\in\N_0$ and $0<\theta<1$.  Also, let $\chi\in C_c^\infty(\R^N)$ be such that $\chi=1$ on a  neighborhood of $K$.  We now apply \eqref{eq:integer-compact} at orders $n$ and $n+1$ to the linear map
\[
 u\longmapsto W_\kappa(y)^{1/2}\mathcal K_\sigma[\chi u](\cdot,y).
\]
So, complex interpolation of $H^n$ with $H^{n+1}$ and of the two weighted spaces $L^2((1+d_G(\cdot,y))^{2n},d\omega_\kappa)$ and $L^2((1+d_G(\cdot,y))^{2n+2},d\omega_\kappa)$, gives \eqref{eq:compact-onevar} at order $s$.  By approximating with smooth, compactly supported functions and using Fatou's lemma, we can extend the estimate to all $b\in H^s(\R^N)$ supported in $K$.  

Using the symmetry of the Dunkl kernel, we can similarly show that the same estimate also holds when the two spatial variables are interchanged.
\end{proof}

\subsection{Mixed estimates for a bilinear kernel.}

Let $a\in H^s(\R^{2N})$ be supported in a fixed compact set $K\subseteq\R^{2N}$.  Recall that $K_a$ is the bilinear kernel associated with $a$, and 
for $r>0$, $K_{a,r}$ denotes the kernel obtained by replacing $a(\xi,\eta)$ by $a(r\xi,r\eta)$. We next obtain the following estimate for the bilinear kernel.

\begin{proposition}\label{prop:mixed-kernel}
Let $s>N_\kappa$. Then, for any $r>0$, we have
\begin{align}
 &V_G(y,r)\int_{\R^N}V_G(x,r)
 \Big(1+\frac{d_G(x,y)}r\Big)^{2s}
 \int_{\R^N}|K_{a,r}(x,y,z)|^2\,d\omega_\kappa (z)d\omega_\kappa (x)
 \lesssim \norm a_{H^s(\R^{2N})}^2,
 \label{eq:mixedA}\\
 &V_G(y,r)\int_{\R^N}V_G(x,r)
 \int_{\R^N}\Big(1+\frac{d_G(z,x)}r\Big)^{2s}
 |K_{a,r}(x,y,z)|^2\,d\omega_\kappa (z)d\omega_\kappa (x)
 \lesssim \norm a_{H^s(\R^{2N})}^2.
 \label{eq:mixedB}
\end{align}
The constants depend only on the fixed compact set and on $s$.
\end{proposition}

\begin{proof}
It suffices to prove the estimates for $r=1$ and smooth functions $a$. The estimates for any $r>0$ then follow by scaling and the homogeneity of the Dunkl measure. Moreover, approximation of $H^s$ functions supported in $K$ by smooth functions extends the estimates to the required space.

For fixed $x,y$ we define a function 
\begin{equation*}\label{eq:Bxy}
 B_{x,y}(\eta)
 =\int_{\R^N}a(\xi,\eta)
 E_\kappa(i\xi,x)E_\kappa(-i\xi,y)\,d\omega_\kappa (\xi).
\end{equation*}
Then, as a function of $z$, $K_a(x,y,z)$ is the one-variable kernel given by
\[
 K_a(x,y,z)=\int_{\R^N} B_{x,y}(\eta)
 E_\kappa(i\eta,x)E_\kappa(-i\eta,z)\,d\omega_\kappa (\eta).
\]
Now, the $\eta$-projection of $K$ is contained in a fixed compact set.  Proposition \ref{prop:compact-onevar} with order zero therefore gives
\begin{equation*}\label{eq:mixedAstep1}
 W_\kappa(x)\int_{\R^N}|K_a(x,y,z)|^2\,d\omega_\kappa (z)
 \lesssim \int_{\R^N}|B_{x,y}(\eta)|^2\,d\eta.
\end{equation*}
Multiplying by $W_\kappa(y)(1+d_G(x,y))^{2s}$, integrating in $x$ and using Fubini's theorem, we get
\begin{align*}
 &W_\kappa(y)\int_{\R^N}W_\kappa(x)(1+d_G(x,y))^{2s}
 \int_{\R^N}|K_a(x,y,z)|^2d\omega_\kappa (z)d\omega_\kappa (x)\\
 &\qquad\lesssim
 \int_{\R^N}W_\kappa(y)\int_{\R^N}(1+d_G(x,y))^{2s}|B_{x,y}(\eta)|^2d\omega_\kappa (x)d\eta.
\end{align*}
For every fixed $\eta$, $B_{x,y}(\eta)$ is the one-variable kernel in the $\xi$ variable associated with the symbol $a(\cdot,\eta)$.  Hence, applying Proposition \ref{prop:compact-onevar} at order $s$ yields
\[
 W_\kappa(y)\int(1+d_G(x,y))^{2s}|B_{x,y}(\eta)|^2d\omega_\kappa (x)
 \lesssim \norm{a(\cdot,\eta)}_{H^s_\xi}^2.
\]
Finally integrating  in $\eta$, we have 
\begin{equation*}\label{eq:anis1}
 \int\norm{a(\cdot,\eta)}_{H^s_\xi}^2d\eta
 =\norm a_{H^s_\xi L^2_\eta}^2
 \le\norm a_{H^s(\R^{2N})}^2.
\end{equation*}
Since $W_\kappa(u)\asymp V_G(u,1)$, this proves \eqref{eq:mixedA} for $r=1$.

To prove \eqref{eq:mixedB}, we first apply Proposition \ref{prop:compact-onevar} at order $s$ in the $\eta$ variable, so that
\begin{equation}\label{eq:mixedBstep1}
 W_\kappa(x)\int(1+d_G(z,x))^{2s}|K_a(x,y,z)|^2d\omega_\kappa (z)
 \lesssim \norm{B_{x,y}}_{H^s_\eta}^2.
\end{equation}
Let us consider the Bessel operator $J_\eta^s=(I-\Delta_\eta)^{s/2}$.  Since $a$ is smooth and compactly supported, Fubini's theorem gives
\[
 J_\eta^sB_{x,y}(\eta)
 =\int J_\eta^sa(\xi,\eta)
 E_\kappa(i\xi,x)E_\kappa(-i\xi,y)\,d\omega_\kappa (\xi).
\]
The order-zero estimate in Proposition \ref{prop:compact-onevar} in the $\xi$ variable gives, for every $\eta$,
\[
 W_\kappa(y)\int|J_\eta^sB_{x,y}(\eta)|^2d\omega_\kappa (x)
 \lesssim\int|J_\eta^sa(\xi,\eta)|^2d\xi.
\]
Integrating in $\eta$ and using Plancherel for the Euclidean Bessel potential, we have
\begin{equation*}\label{eq:anis2}
W_\kappa(y)\int\norm{B_{x,y}}_{H^s_\eta}^2d\omega_\kappa (x)
 \lesssim\norm a_{L^2_\xi H^s_\eta}^2
 \le\norm a_{H^s(\R^{2N})}^2.
\end{equation*}
This, together with \eqref{eq:mixedBstep1}, gives \eqref{eq:mixedB} for $r=1$.
\end{proof}

We next establish some pointwise estimates for the partial transposes. For a function $a$ supported in a fixed compact set in $\mathbb{R}^{2N}$, we define the first and second kernel transposes by
\begin{align}
 (T_{a,r})^{*1}(h,g)(y)
 &=\iint K_{a,r}(x,y,z)h(x)g(z)\,d\omega_\kappa (x)d\omega_\kappa (z),\label{eq:transpose1def}\\
 (T_{a,r})^{*2}(f,h)(z)
 &=\iint K_{a,r}(x,y,z)f(y)h(x)\,d\omega_\kappa (y)d\omega_\kappa (x).
 \label{eq:transpose2def}
\end{align}

\begin{proposition}\label{prop:transpose-pointwise}
Let $s>N_\kappa$ and let $a$ be supported in a fixed compact subset of $\R^{2N}$.  Then
\begin{align}
 |(T_{a,r})^{*1}(h,g)(y)|
 &\lesssim\norm a_{H^s}\M_{G,2}h(y)\M_{G,2}g(y),\label{eq:transpose1point}\\
 |(T_{a,r})^{*2}(f,h)(z)|
 &\lesssim\norm a_{H^s}\M_{G,2}f(z)\M_{G,2}h(z),\label{eq:transpose2point}
\end{align}
with constants independent of $r$. Moreover, let
$\rho_1, \rho_2\in\{\rho,2\}$ for some $1<\rho<2$. Then
\begin{align}
 |(T_{a,r})^{*1}(h,g)(y)|
 &\lesssim\norm a_{H^s}\M_{G,\rho_1}h(y)\M_{G,\rho_2}g(y),\label{eq:transpose1point-pho}\\
 |(T_{a,r})^{*2}(f,h)(z)|
 &\lesssim\norm a_{H^s}\M_{G,\rho_1}f(z)\M_{G,\rho_2}h(z),\label{eq:transpose2point-pho}
\end{align}
where $\rho_j=\rho$ if the corresponding function is spectrally supported in
$B(0,C_0/r)$, provided that $s>N_\kappa+\delta_{\rho_1}+\delta_{\rho_2}$,
where $\delta_2=0$ and $\delta_\rho$ is defined in Lemma~\ref{lem:local-L2}.
\end{proposition}

\begin{proof}
For a fixed $y\in \R^N$, we consider the sets
\[
 A_0=\{x:d_G(x,y)<2r\},\qquad
 A_k=\{x:2^kr\le d_G(x,y)<2^{k+1}r\},\quad k\ge1.
\]
Also, for $x\in \R^N$, we define
\[
 B_0(x)=\{z:d_G(z,x)<2r\},\qquad
 B_\ell(x)=\{z:2^\ell r\le d_G(z,x)<2^{\ell+1}r\},\quad \ell\ge1.
\]
Then, from \eqref{eq:transpose1def} it follows that 
\begin{align*}
(T_{a,r})^{*1}(h,g)(y)&=\sum\limits_{k, \ell=0}^\infty\  \iint\limits_{A_k\times B_\ell(x)} K_{a,r}(x,y,z)h(x)g(z)\,d\omega_\kappa (x)d\omega_\kappa(y) \\
& :=\sum\limits_{k, \ell=0}^\infty I_{k\ell}.
\end{align*}
We first consider the case $k\ge\ell$. Using the Cauchy--Schwarz inequality, \eqref{eq:mixedA}, and the fact that
$1+d_G(x,y)/r\gtrsim 2^k$ on $A_k$, we can write 
\begin{equation}\label{eq:IklA}
 I_{k\ell}
 \lesssim \norm a_{H^s}2^{-ks}S_{k\ell}^{1/2},
\end{equation}
where
\begin{equation}\label{eq:Skl}
 S_{k\ell}=\frac1{V_G(y,r)}
 \int_{A_k}\frac{|h(x)|^2}{V_G(x,r)}
\int_{B_\ell(x)}|g(z)|^2d\omega_\kappa (z)d\omega_\kappa (x).
\end{equation}
If $x\in A_k$ and $\ell\le k$, then it is easy to see that $ B_\ell(x)\subseteq\cO(B(y,C2^kr))$. This, together with the doubling property \eqref{eq:doubling}, implies that
\[
\frac1{V_G(x,r)}\int_{B_\ell(x)}|g|^2d\omega_\kappa 
 \lesssim2^{kN_\kappa}\M_{G,2}g(y)^2.
\]
Also from the definition, we have
\[
\frac1{V_G(y,r)}\int_{A_k}|h(x)|^2d\omega_\kappa (x)
 \lesssim2^{kN_\kappa}\M_{G,2}h(y)^2.
\]
Substituting the above two estimates into \eqref{eq:Skl}, we obtain 
\begin{equation*}\label{eq:SklA}
 S_{k\ell}^{1/2}
\lesssim2^{kN_\kappa}\M_{G,2}h(y)\M_{G,2}g(y),
 \qquad \ell\le k.
\end{equation*}
Thus, we have
\[
 \sum_{k\ge0}\sum_{\ell=0}^k I_{k\ell}
 \lesssim\norm a_{H^s}\M_{G,2}h(y)\M_{G,2}g(y)
 \sum_{k\ge0}(k+1)2^{-k(s-N_\kappa)}.
\]
The last series converges because $s>N_\kappa$.

Now we consider  $\ell>k$.  Using \eqref{eq:mixedB} instead of \eqref{eq:mixedA}, a similar argument as in the earlier case gives 
\begin{equation}\label{eq:IklB}
 I_{k\ell}\lesssim\norm a_{H^s}2^{-\ell s}S_{k\ell}^{1/2}.
\end{equation}
Since $k<\ell$, both $A_k$ and $B_\ell(x)$ lie in an orbit ball centred at $y$ with radius $C2^\ell r$.  So, repeating the earlier argument based on the doubling property, with $\ell$ in place of $k$, yields 
\[
 S_{k\ell}^{1/2}
 \lesssim2^{\ell N_\kappa}\M_{G,2}h(y)\M_{G,2}g(y).
\]
Thus, in this case also
\[
 \sum_{\ell\ge1}\sum_{k=0}^{\ell-1}I_{k\ell}
 \lesssim\norm a_{H^s}\M_{G,2}h(y)\M_{G,2}g(y)
 \sum_{\ell\ge1}\ell2^{-\ell(s-N_\kappa)}<\infty.
\]
Combining the two cases proves \eqref{eq:transpose1point}. Now, \eqref{eq:transpose2point} follows in a similar way by interchanging the two variables.

We now prove \eqref{eq:transpose1point-pho}. For this, let
$m=\max\{k,\ell\}$ and $R=C2^m r$. Then the sets $A_k$ and
$B_\ell(x)$ are contained in $\cO(B(y,R))$. So, for $x\in A_k$, the doubling property \eqref{eq:doubling} gives
\[
 V_G(y,R)/V_G(x,r)\lesssim 2^{mN_\kappa}.
\]
Using this together with Lemma \ref{lem:local-L2}, we obtain
\begin{align*}
\frac1{V_G(x,r)}\int_{B_\ell(x)}|g(z)|^2\,d\omega_\kappa(z)
 &\lesssim 2^{mN_\kappa+2m\delta_{\rho_2}}[\M_{G,\rho_2}g(y)]^2,\\
 \frac1{V_G(y,r)}\int_{A_k}|h(x)|^2\,d\omega_\kappa(x)
 &\lesssim 2^{mN_\kappa+2m\delta_{\rho_1}}[\M_{G,\rho_1}h(y)]^2.
\end{align*}
Thus, we have
\[
 S_{k\ell}^{1/2}\lesssim
 2^{m(N_\kappa+\delta_{\rho_1}+\delta_{\rho_2})}
 \M_{G,\rho_1}h(y)\M_{G,\rho_2}g(y).
\]
Combining this with \eqref{eq:IklA} for $k\ge\ell$ and \eqref{eq:IklB} for $\ell>k$, and using $s>N_\kappa+\delta_{\rho_1}+\delta_{\rho_2}$, we see that 
\begin{align*}
|(T_{a,r})^{*1}(h,g)(y)|
& \lesssim \M_{G,\rho_1}h(y)\M_{G,\rho_2}g(y)
 \sum_{m\ge0}(m+1)2^{-m(s-N_\kappa-\delta_{\rho_1}-\delta_{\rho_2})}\\
 & \lesssim \M_{G,\rho_1}h(y)\M_{G,\rho_2}g(y).    
\end{align*}
This proves the estimate \eqref{eq:transpose1point-pho}. The same argument
can be used to establish \eqref{eq:transpose2point-pho}.
\end{proof}

\begin{remark}\label{rem:no-transpose-symbol}
Proposition \ref{prop:transpose-pointwise} shows that, even if
$(T_{a,r})^{*1}$ or $(T_{a,r})^{*2}$ is not itself a bilinear
Dunkl multiplier operator, the dyadic kernel transposes still
satisfy the required $L^2$-based pointwise estimates. This provides
the mechanism that replaces the explicit Euclidean formulas for
the symbols of the transpose operators.
\end{remark}

\subsection{Support properties for Dunkl Convolution}\label{sec:support}

In this section, we prove some support identities for Dunkl convolutions.

\begin{lemma}\label{lem:product-support}
Let $0<R<a<b$, and let $f,g\in\cS(\R^N)$ satisfy
\begin{equation*}\label{eq:uvsupport}
 \supp\F f\subseteq\{a\le|\xi|\le b\},\qquad
 \supp\F g\subseteq\{|\eta|\le R\}.
\end{equation*}
Then
\begin{equation*}\label{eq:productsupport}
 \supp\F(fg)\subseteq\{a-R\le|\zeta|\le b+R\}.
\end{equation*}
\end{lemma}

\begin{proof}
This follows from the support theorem for distributions associated with
Dunkl translations \cite[Theorem~5.1]{AmriAnkerSifi} (see also \cite[Theorem 1.7]{DziubanskiHejna}), together with
the Dunkl convolution formulas \eqref{Dunkl conv formula}.
\end{proof}

\color{black}
We also need a similar support property for bilinear symbols in which the variables cannot be separated.

\begin{lemma}\label{lem:bilinear-support}
Let $j\in \mathbb{Z}$ and $b$ be continuous and compactly supported in
\begin{equation}\label{eq:HLsupport}
 \{(\xi,\eta):2^{j-1}\le|\xi|\le2^{j+1},\ |\eta|\le2^{j-4}\}.
\end{equation}
For $f,g\in\cS(\R^N)$, let $\mathcal{T}_b(f,g)$ be the bilinear Dunkl multiplier operator with symbol $b$.  Then
\begin{equation}\label{eq:Tboutsupport}
 \supp\F(\mathcal{T}_b(f,g))\subseteq\{c2^j\le|\zeta|\le C2^j\},
\end{equation}
where the constants $c,C$ are independent of $b,j,f$, and $g$.
\end{lemma}

\begin{proof}
By scaling it is enough to consider $j=0$. Let $\chi_1,\chi_2\in C^\infty_c(\R^N)$ be such that
$$\chi_1= 1 \text{ on } \{1/2\le|\xi|\le 2\}\text{ and }\supp \chi_1\subseteq\{1/4\le|\xi|\le 4\},$$
$$\chi_2= 1 \text{ on } \{|\eta|\le 2^{-4}\}\text{ and }\supp \chi_1\subseteq\{|\eta|\le 2^{-3}\}.$$
Let $K_1$ and $K_2$ be compact sets in $\R^N$ such that
$\supp\chi_1\subseteq K_1$ and $\supp\chi_2\subseteq K_2$. We now apply the Stone--Weierstrass theorem on $K_1\times K_2$
using polynomials in the separate coordinate variables. So, we obtain smooth functions $P_n$ of the form
\[
P_n(\xi,\eta)=\sum_{\nu=1}^{M_n}a_{\nu,n}(\xi)c_{\nu,n}(\eta),
 \text{ where } a_{\nu,n},c_{\nu,n}\ \text{are polynomials},
\]
such that $P_n\to b$ uniformly on $K_1\times K_2$. Here, $b$ is understood to be extended by zero outside its compact support.  Let us define
\[
b_n(\xi,\eta)=\chi_1(\xi)\chi_2(\eta)P_n(\xi,\eta).
\]
Then we have $b_n\in C_c^\infty(\R^{2N})$, each $b_n$ is a finite sum of separated smooth factors, and $b_n\to b$ uniformly on $\R^{2N}$. Let us recall the definition $a(D_\kappa)f=\F^{-1}(a\F f)$.  Therefore, we have
\[
 \mathcal{T}_{b_n}(f,g)
 =\sum_{\nu=1}^{M_n}
 \big[(\chi_1a_{\nu,n})(D_\kappa)f\big]
 \big[(\chi_2c_{\nu,n})(D_\kappa)g\big].
\]
Using the supports of $\chi_1$ and $\chi_2$, we see from
Lemma~\ref{lem:product-support} that each product appearing
on the right-hand side has Dunkl-frequency support in
$\{2^{-3}\le|\zeta|\le 2^3\}$.

On the other hand, using the fact that $|E_\kappa(i\xi,x)|\le1$, we have
\[
 \sup_{x\in R^N}|T_{b_n-b}(f,g)(x)|
 \le \norm{b_n-b}_\infty
 \norm{\F f}_{L^1(d\omega_\kappa )}
 \norm{\F g}_{L^1(d\omega_\kappa )}\rightarrow0.
\]
Thus $\mathcal{T}_{b_n}(f,g)\to \mathcal{T}_b(f,g)$ uniformly, and hence also in the sense of tempered distributions.  The Dunkl transform is an automorphism of $\cS'(\R^N)$, and the class of distributions supported in a fixed closed set is closed under distributional convergence.  Therefore, $\F(\mathcal{T}_b(f,g))$ has the same support as
$\F(\mathcal{T}_{b_n}(f,g))$.
\end{proof}

\begin{corollary}\label{cor:outputprojection}
Under the assumptions of Lemma \ref{lem:bilinear-support}, there exists
a real-valued radial function
$\Phi\in C_c^\infty(\R^N\setminus\{0\})$, independent of $j$ and $b$,
such that, if $R_j=\Phi(2^{-j}D_\kappa)$, then
\begin{equation*}\label{eq:Rjidentity}
R_j\mathcal{T}_b(f,g)=\mathcal{T}_b(f,g).
\end{equation*}
Moreover, for $1<p<\infty$, we have 
\begin{equation}\label{eq:RjLP}
\norm{\Big(\sum_j|R_jh|^2\Big)^{1/2}}_{L^q(d\omega_\kappa)}
 \lesssim \norm h_{L^p(d\omega_\kappa)}.
\end{equation}
\end{corollary}
\begin{proof}
The first assertion follows from Lemma \ref{lem:bilinear-support} if we choose the function
$\Phi$ such that $\Phi=1$ on the support of $\F(\mathcal{T}_b(f,g))$. The second assertion follows from the
Littlewood--Paley inequality in Lemma \ref{eq:psi}.
\end{proof}

\section{Proof of the main results}\label{sec:proof}

In this section we prove Theorem \ref{thm:main}. By density, it suffices to consider $f,g\in\mathcal{S}(\mathbb{R}^N)$. The proof is divided into three regions according to the exponents. We first consider the upper triangle, where $p_1,p_2>2$, then the two regions obtained from the upper triangle by duality, and finally the boundary lines $p_1=2$ and $p_2=2$.

We fix $1<\rho<2$ sufficiently close to $2$ so that $2N_\kappa/\rho<s$. Such a choice is possible since $s>N_\kappa$. Moreover, this implies that
$s>N_\kappa+2\delta_\rho$, ensuring that all the conditions on $s$ required
for the refined pointwise estimates are satisfied.

\subsection{Dyadic decomposition of the symbol and proof setup}

Let $\psi\in C_c^\infty(\R^N)$ be a nonnegative radial function such that
\begin{equation*}
 \supp\psi\subseteq\{\tfrac12\le|\xi|\le2\}.
\end{equation*}
 and 
 \begin{equation*}
 \sum_{j\in\Z}\psi(2^{-j}\xi)=1,\quad \xi\ne0.
\end{equation*}
Then for $\xi,\eta\ne0$,
\[
 \sum_{j,k\in\Z}\psi(2^{-j}\xi)\psi(2^{-k}\eta)=1.
\]
We split the pairs $(j,k)$ into three parts as follows 
\[
 |j-k|\le4,\qquad j\ge k+5,\qquad k\ge j+5.
\] 
When $j$ and $k$ are comparable, we set
\begin{equation*}\label{eq:mHHj}
 m_j^{HH}(\xi,\eta)
 =m(\xi,\eta)\psi(2^{-j}\xi)
 \sum_{|k-j|\le4}\psi(2^{-k}\eta).
\end{equation*}
Next, for the high--low part, we define
\begin{equation*}\label{eq:varphi-exact}
 \varphi(u)=\sum_{\ell\le-5}\psi(2^{-\ell}u),\qquad u\ne0,
\end{equation*}
and set $\varphi(0)=1$.  Then $\varphi\in C_c^\infty(\R^N)$ is radial, equals one in a neighborhood of the origin, and
\begin{equation}\label{eq:mHLj}
 m_j^{HL}(\xi,\eta)=m(\xi,\eta)\psi(2^{-j}\xi)\varphi(2^{-j}\eta).
\end{equation}
Finally, we define $m_j^{LH}$ analogously to $m_j^{HL}$, with the roles of $\xi$ and $\eta$ interchanged.
 
Thus, on the set $\{\xi\ne0,\eta\ne0\}$, we have
\begin{equation}\label{eq:decomp}
 m=\sum_{j\in\Z}(m_j^{HH}+m_j^{HL}+m_j^{LH}).
\end{equation}
We denote the three corresponding bilinear multiplier operators by
$\T^{HH}$, $\T^{HL}$, and $\T^{LH}$. To justify the sums, we use the
\emph{one-parameter} truncations defined as follows 
\begin{equation}\label{eq:one-param-trunc}
 m^{(J)}=\sum_{|j|\le J}(m_j^{HH}+m_j^{HL}+m_j^{LH}),\qquad J\ge1.
\end{equation}
In particular, the function $\varphi$ in \eqref{eq:mHLj}
is never truncated, since its derivatives and its Sobolev multiplier norms
are independent of $J$. 

Let us define
\begin{equation*}\label{eq:bpieces}
 b_j^\ast(\xi,\eta)=m_j^\ast(2^j\xi,2^j\eta),
 \qquad \ast\in\{HH,HL,LH\}.
\end{equation*}
Each $b_j^\ast$ is supported in one fixed compact subset of 
$\R^{2N}\setminus\{0\}$. In $m_j^{HL}$ and $m_j^{LH}$, one of the coordinate projections may contain the origin, so we use Proposition~\ref{prop:compact-onevar} for the one-variable mixed estimates. 

Now Lemma~\ref{lem:cutoff} gives
\color{black}
\begin{equation}\label{eq:bjHs}
 \sup_j\norm{b_j^\ast}_{H^s(\R^{2N})}
 \lesssim S_s(m).
\end{equation}

Moreover, we can find $\psi,\phi\in C_c^\infty(\R^N)$, with $\psi$ supported away from the origin, such that the projections associated with $\psi$ and $\phi$, denoted by $\wt P_j$ and $Q_j$, respectively, satisfy
\begin{align}
 T_{m_j^{HH}}(f,g)&=T_{m_j^{HH}}(\wt P_jf,\wt P_jg),\label{eq:HHinputs}\\
 T_{m_j^{HL}}(f,g)&=T_{m_j^{HL}}(\wt P_jf,Q_jg),\label{eq:HLinputs}\\
 T_{m_j^{LH}}(f,g)&=T_{m_j^{LH}}(Q_jf,\wt P_jg).\label{eq:LHinputs}
\end{align}
Furthermore, by Corollary~\ref{cor:outputprojection}, there exist projections $R_j$ associated with a function $\Phi\in C_c^\infty(\R^N\setminus\{0\})$ such that
\begin{equation}\label{eq:output-id-both}
 R_jT_{m_j^{HL}}=T_{m_j^{HL}},\qquad
 R_jT_{m_j^{LH}}=T_{m_j^{LH}}.
\end{equation}

\subsection{Proof for the upper triangle \texorpdfstring{$p_1,p_2>2$}{p1,p2 > 2}}

We assume that
\[
 2<p_1,p_2<\infty,\qquad \frac1p=\frac1{p_1}+\frac1{p_2},\qquad p>1.
\]
For the high--high term, Proposition \ref{prop:pointwise} and \eqref{eq:bjHs} give
\[
 |T_{m_j^{HH}}(f,g)|
 \lesssim S_s(m)
 \M_{G,\rho}(\wt P_jf)\M_{G,\rho}(\wt P_jg).
\]
Here we can use \eqref{eq:pointwise-rho}, since both projections are supported in a compact set away from the origin. Thus Cauchy--Schwarz inequality in $j$, H\"older's inequality in $x$, \eqref{eq:M2vector}, and the Littlewood--Paley inequality give
\begin{align}
 \norm{\T^{HH}(f,g)}_p
 &\lesssim S_s(m)
 \norm{\Big(\sum_j\M_{G,\rho}(\wt P_jf)^2\Big)^{1/2}}_{p_1}
 \norm{\Big(\sum_j\M_{G,\rho}(\wt P_jg)^2\Big)^{1/2}}_{p_2}\notag\\
 &\lesssim S_s(m)\norm f_{p_1}\norm g_{p_2}.\notag
 \label{eq:upperHH}
\end{align}

Next, for the $HL$ part, let  $h\in\cS(\R^N)$ be such that $\norm h_{p'}=1$.  By \eqref{eq:output-id-both}, self-adjointness of the projection operator $R_j$, and \eqref{eq:pointwise-rho} with exponents $(\rho,2)$, we get
\begin{align*}
 &|\ip{\T^{HL}(f,g)}h|\\
 &\le \sum_j\int|T_{m_j^{HL}}(f,g)||R_jh|\,d\omega_\kappa \\
 &\lesssim S_s(m)
 \int\Big(\sum_j \M_{G,\rho}(\wt P_jf)^2\Big)^{1/2}
 \sup_j \M_{G,2}(Q_jg)
 \Big(\sum_j|R_jh|^2\Big)^{1/2}d\omega_\kappa .
\end{align*}
H\"older's inequality with exponents $p_1,p_2,p'$, \eqref{eq:M2vector}, Lemma \ref{lem:lowmax}, and \eqref{eq:RjLP} yield
\begin{equation*}\label{eq:upperHL}
 \norm{\T^{HL}(f,g)}_p
 \lesssim S_s(m)\norm f_{p_1}\norm g_{p_2}.
\end{equation*}
Now, the estimate for the $LH$ part follows in the same way by symmetry.  Thus \eqref{eq:mainbound} holds throughout the upper triangle.

\subsection{Proof for the region obtained by duality when \texorpdfstring{$1<p_1<2$}{1 < p1 < 2}}

We now assume that
\begin{equation}\label{eq:region1}
 1<p_1<2,\qquad 1<p_2,p<\infty,\qquad
 \frac1p=\frac1{p_1}+\frac1{p_2}.
\end{equation}
The condition $p>1$ implies that
\begin{equation*}\label{eq:exponent-geometry}
 p_2>p_1'>2,
 \qquad
 \frac1{p'}=\frac1{p_1'}-\frac1{p_2}<\frac12,
\end{equation*}
and hence,
\begin{equation*}\label{eq:pprime2}
 p_2>2,\qquad p'>2,
 \qquad \frac1{p_1'}=\frac1{p'}+\frac1{p_2}.
\end{equation*}
Let $h\in\cS(\R^N)$ be such that $\norm h_{p'}=1$ and define
\[
 \Lambda_m(f,g,h)=\int\T_m(f,g)(x)h(x)\,d\omega_\kappa (x).
\]
We now estimate the three parts of \eqref{eq:decomp} separately.

For the high--high part, Fubini's theorem and the definition of the first kernel transpose give
\begin{equation}\label{eq:HHdualidentity}
 \Lambda^{HH}(f,g,h)
 =\sum_j\int \wt P_jf(y)
 (T_{m_j^{HH}})^{*1}(h,\wt P_jg)(y)\,d\omega_\kappa (y).
\end{equation}
In view of \eqref{eq:bjHs}, using \eqref{eq:transpose1point} with exponents $(2,\rho)$, we have
\[
 |(T_{m_j^{HH}})^{*1}(h,\wt P_jg)|
 \lesssim S_s(m)\M_{G,2}h\,\M_{G,\rho}(\wt P_jg).
\]
Substituting this into \eqref{eq:HHdualidentity}, applying the Cauchy--Schwarz inequality, and using H\"older's inequality with $p_1,p',p_2$, we get
\begin{align*}
 |\Lambda^{HH}(f,g,h)|
 &\lesssim S_s(m)
 \int
 \Big(\sum_j|\wt P_jf|^2\Big)^{1/2}
 \M_{G,2}h
 \Big(\sum_j\M_{G,\rho}(\wt P_jg)^2\Big)^{1/2}d\omega_\kappa \\
  &\lesssim S_s(m) \norm{\Big(\sum_j|\wt P_jf|^2\Big)^{1/2}}_{p_1}\norm{\M_{G,2}h}_{p'} \norm{\Big(\sum_j\M_{G,\rho}(\wt P_jg)^2\Big)^{1/2}}_{p_2}
\end{align*}
By Lemma \ref{eq:psi}, we have
\[\norm{\Big(\sum_j|\wt P_jf|^2\Big)^{1/2}}_{p_1}\lesssim \norm f_{p_1}.\]
Since $p'>2$, by the boundedness of the orbit maximal operator,
\[
 \norm{\M_{G,2}h}_{p'}^2
 =\norm{\M_G(|h|^2)}_{p'/2}
 \lesssim\norm h_{p'}^2.
\]
Again, since $p_2>2>\rho$, applying \eqref{eq:M2vector} and then Lemma \ref{eq:psi} yields
\[\norm{\Big(\sum_j\M_{G,\rho}(\wt P_jg)^2\Big)^{1/2}}_{p_2}\lesssim \norm{\Big(\sum_j|\wt P_jg|^2\Big)^{1/2}}_{p_2}\lesssim \norm g_{p_2}\]
Thus, combining these three estimates, we obtain
\begin{equation}\label{eq:HHdualbound}
 |\Lambda^{HH}(f,g,h)|
 \lesssim S_s(m)\norm f_{p_1}\norm g_{p_2}\norm h_{p'}.
\end{equation}

Next, we proceed to the high--low part.  By applying \eqref{eq:output-id-both}, we can write
\[
 \int T_{m_j^{HL}}(f,g)h\,d\omega_\kappa 
 =\int T_{m_j^{HL}}(f,g)R_jh\,d\omega_\kappa .
\]
Now, Fubini's theorem and \eqref{eq:HLinputs} give
\begin{equation*}\label{eq:HLdualidentity}
 \Lambda^{HL}(f,g,h)
 =\sum_j\int \wt P_jf(y)
 (T_{m_j^{HL}})^{*1}(R_jh,Q_jg)(y)\,d\omega_\kappa (y).
\end{equation*}
Then, \eqref{eq:transpose1point-pho} with exponents $(\rho,2)$ and the Cauchy--Schwarz inequality imply
\[
 |\Lambda^{HL}(f,g,h)|
 \lesssim S_s(m)\int
 \Big(\sum_j|\wt P_jf|^2\Big)^{1/2}
 \Big(\sum_j\M_{G,\rho}(R_jh)^2\Big)^{1/2}
 \sup_j\M_{G,2}(Q_jg)\,d\omega_\kappa .
\]
So, similar to the previous estimate, H\"older's inequality with $p_1,p',p_2$, \eqref{eq:M2vector} for $R_jh$ (as $p'>2$), Lemma \ref{eq:psi} for $f$, and Lemma \ref{lem:lowmax} for $g$ give
\begin{equation}\label{eq:HLdualbound}
 |\Lambda^{HL}(f,g,h)|
 \lesssim S_s(m)\norm f_{p_1}\norm g_{p_2}\norm h_{p'}.
\end{equation}

For the low--high part, we again insert $R_jh$ using \eqref{eq:output-id-both}. So,  Fubini's theorem gives
\begin{equation*}\label{eq:LHdualidentity}
 \Lambda^{LH}(f,g,h)
 =\sum_j\int Q_jf(y)
 (T_{m_j^{LH}})^{*1}(R_jh,\wt P_jg)(y)\,d\omega_\kappa (y).
\end{equation*}
Now, using \eqref{eq:transpose1point-pho} with exponents $(\rho,\rho)$ and the inequality
\[
 \sum_j |Q_jf|A_jB_j
 \le \sup_j|Q_jf|\Big(\sum_jA_j^2\Big)^{1/2}
 \Big(\sum_jB_j^2\Big)^{1/2},
\]
we obtain
\begin{align*}
 |\Lambda^{LH}(f,g,h)|
 &\lesssim S_s(m)\int
 \sup_j|Q_jf|
 \Big(\sum_j\M_{G,\rho}(R_jh)^2\Big)^{1/2}
 \Big(\sum_j\M_{G,\rho}(\wt P_jg)^2\Big)^{1/2}d\omega_\kappa .
\end{align*}
Now, \eqref{eq:lowpoint} and the $L^{p_1}$ boundedness of $\M_G$ give
\[
\norm{\sup_j|Q_jf|}_{p_1}\lesssim\norm f_{p_1}.
\]
Since $p',p_2>2$, estimating the other two terms in the same way as before, we finally get
\begin{equation}\label{eq:LHdualbound}
 |\Lambda^{LH}(f,g,h)|
 \lesssim S_s(m)\norm f_{p_1}\norm g_{p_2}\norm h_{p'}.
\end{equation}
Combining \eqref{eq:HHdualbound}, \eqref{eq:HLdualbound}, and \eqref{eq:LHdualbound}, and then taking the supremum over $\norm h_{p'}=1$, we obtain \eqref{eq:mainbound} in the region \eqref{eq:region1}.

\subsection{Proof for the region obtained by duality when \texorpdfstring{$1<p_2<2$}{1 < p2 < 2}}
If $1<p_2<2$ and $p>1$, then
\[
 p_1>p_2'>2,\qquad p'>2,
 \qquad \frac1{p_2'}=\frac1{p_1}+\frac1{p'}.
\]
Hence, a symmetric argument analogous to that in the previous region, with the roles of $p_1$ and $p_2$ interchanged, yields the desired results in this region and is therefore omitted.

\subsection{Proof on the boundary lines \texorpdfstring{$p_1=2$ or $p_2=2$}{p1 = 2 or p2 = 2}}
Note that, since $p>1$, the exponents $p_1$ and $p_2$ cannot both be at most $2$. Indeed, if $p_1,p_2\le 2$, then 
$1/p=1/p_1+1/p_2\ge1$, with equality only when $p_1=p_2=2$. Hence, the regions considered above cover all points in the required range of exponents except for the two lines along which exactly one of the input exponents equals $2$.

We consider only the case $p_1=2$. The case $p_2=2$ can be treated by a symmetric argument. So, let $p_1=2$. Since $p>1$, we must have $p_2>2$. 
Choose $p_1^-<2<p_1^+$ sufficiently close to $2$ so that
\[
 \frac1{p^-}=\frac1{p_1^-}+\frac1{p_2}<1,
 \qquad
 \frac1{p^+}=\frac1{p_1^+}+\frac1{p_2}<1.
\]
Then, the boundedness of $\mathcal{T}_m$ established above  implies that
\[
 \T_m:L^{p_1^-}\times L^{p_2}\to L^{p^-},
 \qquad
 \T_m:L^{p_1^+}\times L^{p_2}\to L^{p^+},
\]
with norms bounded by a constant times $ S_s(m)$.

Let $0<\theta<1$ be such that
\[
 \frac12=\frac{1-\theta}{p_1^-}+\frac\theta{p_1^+}.
\]
Then from above we get,
\[
 \frac1p=\frac{1-\theta}{p^-}+\frac\theta{p^+}
 =\frac12+\frac1{p_2}.
\]
Hence, Lemma \ref{lem:bilinear-interpolation} gives
\[
 \T_m:L^2\times L^{p_2}\to L^p,
\]
with norms bounded by a constant times $ S_s(m)$.

We have now covered the required range of exponents $1<p_1,p_2,p<\infty$ with
$1/p=1/p_1+1/p_2$. The estimates above hold for
$\T_{m^{(J)}}$, uniformly in $J$, where $m^{(J)}$ is the
one-parameter truncation defined in \eqref{eq:one-param-trunc}.

Since
$s>N_\kappa\ge N$, Lemma~\ref{lem:cutoff} gives
$\|m\|_\infty\lesssim S_s(m)$. Now, let $\Theta_J$ denote the cutoff function given by the sum of the three partition factors in \eqref{eq:one-param-trunc}. Since $\psi\ge0$
and $\sum_j\psi(2^{-j}\xi)=1$ for $\xi\ne0$, we have
$0\le\Theta_J\le1$.
For $\xi\ne0$ and $\eta\ne0$, we have 
$\Theta_J(\xi,\eta)\to1$ as $J\to\infty$. The set
$\{\xi=0\}\cup\{\eta=0\}$ has
$d\omega_\kappa\otimes d\omega_\kappa$-measure zero. Therefore,
$|m^{(J)}|\le|m|$ almost everywhere. Since $m$ is bounded and $f, g$ are Schwartz functions, applying the dominated convergence theorem  to  \eqref{eq:bilinear-def}, we obtain
$T_{m^{(J)}}(f,g)(x)\to T_m(f,g)(x)$ for all $x\in \R^N$.
Finally, Fatou's lemma gives \eqref{eq:mainbound} for
$f, g \in \cS(\R^N)$.

This completes the proof of Theorem \ref{thm:main}.

\subsection{The Coifman--Meyer consequence}\label{sec:CM}

\begin{proof}[Proof of Corollary \ref{cor:CM}]
Let $\Psi \in C^\infty_c(\R^{2N})$ be as in \eqref{eq:Psi}.  For a multi-index $\nu=(\alpha,\beta)\in  \N_0^{2N}$ with $|\nu|\le n$, Leibniz' rule and the condition \eqref{eq:CM} give
\begin{align*}
 |\partial^\nu[\Psi((\xi, \eta))m(2^j(\xi, \eta))]|
 &\lesssim
 \sum_{\mu\le\nu}
 |\partial^{\nu-\mu}\Psi((\xi, \eta))|
 2^{j|\mu|}|\partial^\mu m(2^j(\xi, \eta))|\\
 &\lesssim
 \max_{|\alpha|+|\beta|\le n}A_{\alpha,\beta},
\end{align*}
uniformly in $j$.  Since $\supp\Psi$ has finite Lebesgue measure, we have
\begin{equation*}\label{eq:HMfromCM}
\sup_j\norm{\Psi(\cdot)m(2^j\cdot)}_{H^n(\R^{2N})}
 \lesssim
 \max_{|\alpha|+|\beta|\le n}A_{\alpha,\beta}.
\end{equation*}
Since $n>N_\kappa$, applying Theorem \ref{thm:main} with $s=n$ gives \eqref{eq:CMbound}.
\end{proof}

\section*{Acknowledgements}

The first named author was supported by the Australian Research Council Discovery Project DP260101083. The second named author was supported by an Institute Postdoctoral Fellowship at IIT Bombay. The authors used OpenAI tools to assist with the research and preparation of this manuscript. The authors rewrote the manuscript, reviewed the final version, and verified the mathematical arguments. They take full responsibility for its content.

\end{document}